%% file: main.tex
\documentclass[a4paper,12pt,reqno]{amsart}  

\usepackage{amsmath}
\usepackage{tikz-cd}
\usepackage{amssymb}
\usepackage{amsthm}
\usepackage{amsfonts}
\usepackage{mathtools}
\usepackage{comment}
\usepackage{mathrsfs}
\usepackage{pifont}
\usepackage[noadjust]{cite}
\usepackage{enumerate}
\usepackage{here}
\usepackage{autobreak}
\usepackage{wrapfig}
\usepackage{graphicx}
\usepackage{lscape}
\usepackage[colorlinks]{hyperref}  
\usepackage{xcolor}
\hypersetup{
	bookmarksnumbered=true,
    colorlinks=true,
    citecolor=blue,
    linkcolor=purple,
    urlcolor=orange,
}
\usepackage{mleftright} 
\usepackage{extpfeil} 
\usepackage{tikz}
\usetikzlibrary{arrows} 
\usetikzlibrary{cd, decorations.pathmorphing} 

\usepackage{pgfplots}
\pgfplotsset{compat=1.18}

\usepackage[capitalize, nameinlink]{cleveref}

\numberwithin{equation}{section}

\theoremstyle{plain}

\newtheorem{thm}{Theorem}[section]
\crefname{thm}{Theorem}{Theorems}

\newtheorem{lem}[thm]{Lemma}
\crefname{lem}{Lemma}{Lemmas}
\newtheorem{prop}[thm]{Proposition}
\crefname{prop}{Proposition}{Propositions}

\crefname{cor}{Corollary}{Corollaries}

\newtheorem*{claim*}{Claim}
\newtheorem*{thm*}{Theorem}

\newtheorem{introthm}{Theorem}[section]

\crefname{introthm}{Theorem}{Theorems}
\crefname{introprop}{Proposition}{Propositions}
\crefname{introcor}{Corollary}{Corollaries}

\theoremstyle{definition}

\newtheorem{dfn}[thm]{Definition}
\crefname{dfn}{Definition}{Definitions}

\newtheorem{setup}[thm]{Setup}
\crefname{setup}{Setup}{Setups}

\crefname{eg}{Example}{Examples}
\newtheorem*{Ack}{Acknowledgement}

\newtheorem*{Rels}{Related Works}
\newtheorem*{AI}{AI Usage}

\theoremstyle{remark}
\newtheorem{rem}[thm]{Remark}
\crefname{rem}{Remark}{Remarks}

\usepackage{enumitem} 

\DeclareMathOperator{\Ext}{Ext}

\DeclareMathOperator{\Pic}{Pic}

\DeclareMathOperator{\Stab}{Stab}

\DeclareMathOperator{\Amp}{Amp}

\DeclareMathOperator{\Spec}{Spec}

\DeclareMathOperator{\Coker}{Coker}

\DeclareMathOperator{\rk}{rk}

\DeclareMathOperator{\id}{id}

\DeclareMathOperator{\GL}{GL}

\DeclareMathOperator{\Qcoh}{Qcoh}

\DeclareMathOperator{\Perf}{Perf}

\DeclareMathOperator{\pr}{pr}

\newcommand\Hom{\mathop{\mathrm{Hom}}\nolimits}
\newcommand\RHom{\mathop{\mathbf{R}\mathrm{Hom}}\nolimits}
\newcommand{\PP}[1]{\mathbb{P}^{#1}}

\newcommand{\abs}[1]{\lvert{#1}\rvert}
\newcommand{\norm}[1]{\lVert{#1}\rVert}
\newcommand{\lderived}{\mathbf{L}}
\newcommand{\rderived}{\mathbf{R}}
\newcommand{\GLt}{\widetilde{\GL}^{+}(2,\RB)}

\newcommand\dual{\raise0.9ex\hbox{$\scriptscriptstyle\vee$}}

\newcommand{\AB}{\mathbb{A}}
\newcommand{\CB}{\mathbb{C}}

\newcommand{\GB}{\mathbb{G}}

\newcommand{\RB}{\mathbb{R}}

\newcommand{\QB}{\mathbb{Q}}
\newcommand{\ZZ}{\mathbb{Z}}

\newcommand{\AC}{\mathcal{A}}
\newcommand{\BC}{\mathcal{B}}
\newcommand{\CC}{\mathcal{C}}

\newcommand{\EC}{\mathcal{E}}
\newcommand{\FC}{\mathcal{F}}
\newcommand{\GC}{\mathcal{G}}
\newcommand{\HC}{\mathcal{H}}

\newcommand{\LC}{\mathcal{L}}
\newcommand{\MC}{\mathcal{M}}

\newcommand{\PC}{\mathcal{P}}

\newcommand{\SC}{\mathcal{S}}

\newcommand{\UC}{\mathcal{U}}
\newcommand{\VC}{\mathcal{V}}

\newcommand{\ZC}{\mathcal{Z}}

\newcommand{\OO}{\mathscr{O}}

\usepackage{etoolbox} 

\author{Yuki Mizuno}
\address[Y.Mizuno]{Mathematical Institute, Utrecht University, Budapestlaan~6, 3584~CD Utrecht, The Netherlands}
\email{\href{mailto:y.mizuno@uu.nl}{y.mizuno@uu.nl}}

\author{Tomoki Yoshida}
\address[T.Yoshida]{Department~of~Mathematics, School~of~Science~and~Engineering, Waseda~University, Ohkubo~3-4-1, Shinjuku, Tokyo~169-8555, Japan}
\email{\href{mailto:tomoki_y@asagi.waseda.jp}{tomoki\_y@asagi.waseda.jp}}

\title[Projectivity of Bridgeland moduli spaces]{Projectivity of Bridgeland moduli spaces}
\date{December 20, 2026}
\keywords{Bridgeland stability condition, moduli space, Bayer--Macr\`i divisor.}
\subjclass[2020]{14F08 (primary), 14D20, 14D23, 14C20 (secondary).}

\newcommand{\Knum}{K_{\mathrm{num}}}
\newcommand{\MCss}{\MC^{\mathrm{ss}}}  
\newcommand{\Mst}{M^{\mathrm{st}}}

\DeclareMathOperator{\Sym}{Sym}

\DeclareMathOperator{\Proj}{\mathbf{Proj}}
\creflabelformat{enumi}{#2(#1)#3}

\begin{document}

\begin{abstract}
Let $X$ be a projective scheme over $\CB$. For every stability condition in the distinguished component of the stability manifold $\Stab(X)$, we prove that the Bayer--Macr\`i divisor is ample on each nonempty good moduli space of semistable objects of a fixed numerical class. In particular, these moduli spaces are projective.
\end{abstract}

\maketitle

\setcounter{tocdepth}{1} 
\tableofcontents

\setcounter{section}{-1}
\input{introduction.tex}
\input{contents}
\renewcommand{\MR}[1]{}
\bibliographystyle{amsalpha}
\bibliography{converted_bibtex_tyoshida}

\end{document}

%% file: introduction.tex
\section{Introduction}\label{section: introduction}

Let $X$ be a projective scheme over $\CB$, $\Stab(X)$ be the space of numerical Bridgeland stability conditions on $D^b(X)$, and $\Stab^\dagger(X)$ be the distinguished component constructed by Li--Liu--Liu--Macr\`i--Perry--Stellari--Zhao \cite{preprint_chunyi_zhiyu_ziqi_emanuele_alexander_paolo_xiaolei_2026_stability_conditions_and_moduli_spaces_on_projective_families} and  Cheng \cite{preprint_yiran_2026_a_remark_on_the_full_support_property}.
For any $\sigma\in\Stab^\dagger(X)$, the moduli stack of $\sigma$-semistable objects of a fixed numerical class and phase admits a proper good moduli space by \cite[Theorem~21.24(3)]{bayer_lahoz_macri_perry_stellari_2021_stability_conditions_in_families} and \cite[Remark~8.18]{preprint_chunyi_zhiyu_ziqi_emanuele_alexander_paolo_xiaolei_2026_stability_conditions_and_moduli_spaces_on_projective_families}.
Therefore, it is natural to ask whether these spaces are projective and, more specifically, whether their Bayer--Macr\`i divisors are ample (see \cite[Section~1.7]{preprint_chunyi_zhiyu_ziqi_emanuele_alexander_paolo_xiaolei_2026_stability_conditions_and_moduli_spaces_on_projective_families}).
For stable objects, the question of ampleness was raised by Bayer--Macr\`i \cite[Question~1 and Theorem~1.3]{bayer_macri_2014_projectivity_and_birational_geometry_of_bridgeland_moduli_spaces}, who settled it for K3 surfaces.

\subsection{Results}\label{subsection: results}
In this paper, we answer these questions affirmatively for the distinguished component $\Stab^\dagger(X)$.
For $\sigma\in\Stab(X)$ and $v\in\Knum(X)$, let $M_\sigma(v)$ be the good moduli space of $\sigma$-semistable objects of class $v$ and phase in $(0,2]$ when it exists, $\Mst_\sigma(v)$  be the stable locus of $M_\sigma(v)$, and $\ell_\sigma^v$ be the Bayer--Macr\`i divisor on $M_\sigma(v)$.

\begin{introthm}[\cref{theorem: projectivity on projective schemes}]
\label{theorem in intro: projectivity}
Let $X$ be a projective scheme over $\CB$ and $\sigma\in\Stab^\dagger(X)$.
For every $v\in\Knum(X)$ with $M_\sigma(v)\ne\emptyset$, $\ell_\sigma^v$ is ample.
In particular, $M_\sigma(v)$ is a projective scheme.
\end{introthm}

In particular, \cref{theorem in intro: projectivity} applies to every geometric stability condition on surfaces by \cite[Theorem~5.36]{dell_2025_stability_conditions_on_free_abelian_quotients} and \cite[Remark~1.2]{preprint_chunyi_zhiyu_ziqi_emanuele_alexander_paolo_xiaolei_2026_stability_conditions_and_moduli_spaces_on_projective_families}.

\begin{rem}
Let $\CC\subset\Stab^\dagger(X)$ be a chamber as in \cite[Question~1]{bayer_macri_2014_projectivity_and_birational_geometry_of_bridgeland_moduli_spaces}.
For $\sigma\in\CC$, up to an even shift, we have $M_\CC(v)=\Mst_\sigma(v)$ and $\ell(\sigma)=\ell_\sigma^v|_{M_\CC(v)}$.
Thus, $\ell(\CC)\subset\Amp(M_\CC(v))$ by \cref{theorem in intro: projectivity}.
Note that \cref{theorem in intro: projectivity} requires neither the genericity of $\sigma$ nor the existence of a universal family.
The coarse moduli space $\Mst_\sigma(v)$ of stable objects is quasi-projective even on walls, which answers \cite[Question~1.6]{schmidt_2020_bridgeland_stability_on_threefolds_some_wall_crossings} for $\sigma\in\Stab^\dagger(X)$.
\end{rem}

\begin{rem}
For a flat projective family over a quasi-projective complex variety, \cref{theorem in intro: projectivity} applies fiberwise to any stability condition in the relative distinguished component.
This answers the question on projectivity in \cite[Section~1.7]{preprint_chunyi_zhiyu_ziqi_emanuele_alexander_paolo_xiaolei_2026_stability_conditions_and_moduli_spaces_on_projective_families} (see \cref{remark: projectivity in families}).
\end{rem}

The key observation for the proof is that it suffices to prove the ampleness of the Bayer--Macr\`i divisors for all numerical classes at one point of a connected component.

\begin{introthm}[\cref{theorem: propagation}]
\label{theorem in intro: propagation}
Let $\sigma_0\in\Stab(X)$ be a stability condition over $\Spec\CB$ (see \cref{setup: basic conditions of sigma}) and $\Sigma$ the connected component containing $\sigma_0$.
Assume that $\ell_{\sigma_0}^v$ is ample for every $v\in\Knum(X)$.
Then $\ell_\sigma^v$ is ample for every $\sigma\in\Sigma$ and $v\in\Knum(X)$ with $M_\sigma(v)\ne\emptyset$.
In particular, the conclusion holds if $\Sigma$ contains an algebraic stability condition.
\end{introthm}

We prove \cref{theorem in intro: propagation} by showing that the Bayer--Macr\`i divisor remains ample under wall-crossing.
To pass from a chamber to a wall, it suffices to check ampleness on the strictly semistable locus of the moduli space on the wall.

We first deduce \cref{theorem in intro: projectivity} for $\PP{n}$ from \cref{theorem in intro: propagation} by showing that $\Stab^\dagger(\PP{n})$ contains an algebraic stability condition.
For a closed immersion $\iota\colon X\hookrightarrow\PP{n}$ and suitable stability conditions on $X$ and $\PP{n}$, pushforward by $\iota$ induces a finite morphism of moduli spaces preserving the Bayer--Macr\`i divisors.
Thus, we obtain ampleness at one point of $\Stab^\dagger(X)$ and apply \cref{theorem in intro: propagation} again.

\begin{Rels}
For the projectivity of Bridgeland moduli spaces, see 
\cite{bayer_macri_2014_projectivity_and_birational_geometry_of_bridgeland_moduli_spaces, minamide_yanagida_yoshioka_2014_some_moduli_spaces_of_bridgelands_stability_conditions} for K3 surfaces and abelian surfaces, \cite{nuer_2016_projectivity_and_birational_geometry_of_bridgeland_moduli_spaces_on_an_enriques_surface,nuer_yoshioka_2020_mmp_via_wallcrossing_for_moduli_spaces_of_stable_sheaves_on_an_enriques_surface} for Enriques surfaces and \cite{nuer_2025_stable_sheaves_on_bielliptic_surfaces_from_the_classical_to_the_modern} for bielliptic surfaces.
For $\PP{2}$ and del Pezzo surfaces of Picard rank two, projectivity was proved using moduli spaces of quiver representations \cite{arcara_bertram_coskun_2013_the_minimal_model_program_for_the_hilbert_scheme_of_points_on_mathbbp2_and_bridgeland_stability,arcara_miles_2017_projectivity_of_bridgeland_moduli_spaces_on_del_pezzo_surfaces_of_picard_rank_2}.
On an arbitrary smooth projective surface, Tajakka \cite{tajakka_2023_uhlenbeck_compactification_as_a_bridgeland_moduli_space} proved the ampleness of the Bayer--Macr\`i divisor on the vertical wall for classes of positive rank.
Pavel--Tajakka \cite{preprint_mihai_tuomas_2026_projectivity_of_moduli_spaces_in_the_higherrank_dtpt_correspondence} proved projectivity on the higher-rank DT/PT wall for certain threefolds of Picard rank one.
\end{Rels}

\begin{AI}
The authors used GPT-6.2 Astra and Claude Fable 5.2 throughout the preparation of this work.
The authors independently checked and reconstructed all mathematical arguments and proofs developed with AI assistance. The authors take full responsibility for the mathematical content of this paper, including any errors. 
\end{AI}

\begin{Ack}
    We thank Shu Nimura for comments on the manuscript draft. 
    Y.M. was supported by NWO (doi:10.61686/RZKLF82806) and T.Y. acknowledges support from OpenAI through the ChatGPT for Academic Researchers program.
\end{Ack}

%% file: contents.tex
\section{Preliminaries}\label{section: preliminaries}

\subsection{Bridgeland stability conditions}\label{subsection: Bridgeland stab cond}
Let $X$ be a projective scheme over $\CB$.
We write $\Knum(X)$ for the quotient of $K_0(D^b(X))$ by the right kernel of the Euler pairing
$\chi\colon K_0(\Perf(X))\times K_0(D^b(X))\to\ZZ$.
It is a free abelian group of finite rank.
We fix a norm on $\Knum(X)_\RB$ and use the induced operator norm on $\Hom(\Knum(X),\CB)$.

\begin{dfn}[{\cite{bridgeland_2007_stability_conditions_on_triangulated_categories}}]
\label[dfn]{definition: stability condition}
A \emph{slicing} of $D^b(X)$ is a collection $\PC=(\PC(\phi))_{\phi\in\RB}$ of full additive
subcategories satisfying the following conditions.
\begin{enumerate}
\item $\PC(\phi+1)=\PC(\phi)[1]$ for every $\phi\in\RB$.
\item $\Hom(E_1,E_2)=0$ for $E_j\in\PC(\phi_j)$ with $\phi_1>\phi_2$.
\item For each $0\ne E\in D^b(X)$ there are exact triangles
$E_{j-1}\to E_j\to A_j\to E_{j-1}[1]$ $(1\leq j\leq m)$ with $E_0=0$, $E_m=E$
and $0\ne A_j\in\PC(\phi_j)$ for some $\phi_1>\cdots>\phi_m$.
\end{enumerate}
The objects $A_j$ are the \emph{Harder--Narasimhan factors} of $E$. 
\end{dfn}

\begin{dfn}
A \emph{(Bridgeland) stability condition} on $D^b(X)$ is a pair
$\sigma=(Z,\PC)$ of a homomorphism $Z\colon\Knum(X)\to\CB$, called the \emph{central charge},
and a slicing $\PC$ such that $Z(E)\in\RB_{>0}e^{\sqrt{-1}\pi\phi}$ for every $0\ne E\in\PC(\phi)$,
and such that the \emph{support property} holds.
That is, there is a constant $c_\sigma>0$ with
$\norm{[E]}\leq c_\sigma\abs{Z(E)}$ for every $\phi\in\RB$ and $E\in\PC(\phi)$.

For an interval $I\subset\RB$, we denote by $\PC(I)$ the extension-closed subcategory
generated by $\PC(\phi)$ for $\phi\in I$.
We write $\AC_\sigma\coloneqq\PC((0,1])$ for the heart of $\sigma=(Z,\PC)$.
Each $\PC(\phi)$ is an abelian category of finite length.
Additionally, we recall the following notions.
\begin{itemize}
    \item We call $\sigma$ \emph{rational} if $Z(\Knum(X))\subset\QB+\sqrt{-1}\QB$.
    \item We call $\sigma$ \emph{algebraic} if $\AC_\sigma$ is of finite length and has only finitely many simple objects up to isomorphism.
    \item A nonzero object of $\PC(\phi)$ is called \emph{$\sigma$-semistable of phase $\phi$}. It is \emph{$\sigma$-stable} if it is simple in $\PC(\phi)$, and \emph{$\sigma$-polystable} if it is a direct sum of simple objects.
    \item We call $\sigma$ \emph{geometric} if all skyscraper sheaves $\OO_x$ are stable of the same phase for every closed point $x\in X$.
    \item We write $\Stab(X)$ for the set of stability conditions on $D^b(X)$.
    By Bridgeland's deformation theorem, the forgetful map
    \[
    \ZC\colon\Stab(X)\to\Hom(\Knum(X),\CB),\quad
    \sigma=(Z_\sigma,\PC_\sigma)\mapsto Z_\sigma
    \]
    is a local homeomorphism (\cite[Theorem~1.2]{bridgeland_2007_stability_conditions_on_triangulated_categories}, \cite[Theorem~11.10]{bayer_macri_stellari_2016_the_space_of_stability_conditions_on_abelian_threefolds_and_on_some_calabiyau_threefolds}).
    In particular, $\Stab(X)$ is a complex manifold.
    \item The universal cover $\GLt$ of $\GL^+(2,\RB)$ acts on $\Stab(X)$ by
    $(Z,\PC)\cdot(G,\gamma)=(G^{-1}Z,\PC(\gamma(-)))$, where $\gamma\colon\RB\to\RB$ is a lift of the action of $G$ on phases \cite[Lemma~8.2]{bridgeland_2007_stability_conditions_on_triangulated_categories}.
\end{itemize}
\end{dfn}

\begin{dfn}
\label[dfn]{definition: mass and metric}
Let $\sigma=(Z,\PC)\in\Stab(X)$ and $0\ne E\in D^b(X)$.
Let $A_1,\ldots,A_m$ be the Harder--Narasimhan factors of $E$ with $A_j\in\PC(\phi_j)$ and $\phi_1>\cdots>\phi_m$.
We define $\phi_\sigma^+(E)\coloneqq\phi_1$, $\phi_\sigma^-(E)\coloneqq\phi_m$, and the \emph{mass} of $E$ with respect to $\sigma$ by
$m_\sigma(E)\coloneqq\sum_{j=1}^m\abs{Z(A_j)}$.
If $E$ is $\sigma$-semistable, we write $\phi_\sigma(E)$ for the common value of $\phi_\sigma^\pm(E)$.

For $\sigma,\tau\in\Stab(X)$, we define the \emph{Bridgeland metric} by
\[
d(\sigma,\tau)\coloneqq\sup_{0\ne E\in D^b(X)}
\max\left\{
\abs{\phi_\sigma^+(E)-\phi_\tau^+(E)},
\abs{\phi_\sigma^-(E)-\phi_\tau^-(E)},
\left|\log\frac{m_\sigma(E)}{m_\tau(E)}\right|
\right\}\in[0,\infty].
\]
\end{dfn}
Note that $\norm{[E]}\leq c_\sigma m_\sigma(E)$ by applying the support property to the Harder--Narasimhan factors of $E$.

Next, we recall the hypotheses on stability in families that we will use.
\begin{setup}\label[setup]{setup: basic conditions of sigma}
Let $X$ be a projective scheme over $\CB$ and $\sigma\in\Stab(X)$.
Assume that $\sigma$ is a stability condition on $D^b(X)$ over $\Spec\CB$
with respect to $\Knum(X)$ in the sense of
\cite[Definition~8.17]{preprint_chunyi_zhiyu_ziqi_emanuele_alexander_paolo_xiaolei_2026_stability_conditions_and_moduli_spaces_on_projective_families}.
Since $\sigma$ satisfies the support property, this is equivalent to the following three conditions (see also \cite[Lemma~8.22]{preprint_chunyi_zhiyu_ziqi_emanuele_alexander_paolo_xiaolei_2026_stability_conditions_and_moduli_spaces_on_projective_families}).
\begin{enumerate}
\item Semistability is open in families of relatively perfect complexes.
\item For each Dedekind scheme $C$ essentially of finite type over $\CB$,
there is a Harder--Narasimhan structure on $D^b(X\times C)$ over $C$
inducing the base change of $\sigma$ on each fiber.
\item Semistable objects of fixed numerical class and phase are bounded.
\end{enumerate}
\end{setup}

The following lemma shows that \cref{setup: basic conditions of sigma} is a condition on connected components of $\Stab(X)$. It follows by the same argument as in the proof of \cite[Corollary~10.5]{preprint_chunyi_zhiyu_ziqi_emanuele_alexander_paolo_xiaolei_2026_stability_conditions_and_moduli_spaces_on_projective_families}, working over $\Spec\CB$ with numerical lattice $\Knum(X)$.
\begin{lem}\label[lem]{lemma: conditions over a field}
Let $\Sigma\subset\Stab(X)$ be a connected component.
If one stability condition in $\Sigma$ satisfies \cref{setup: basic conditions of sigma}, then every stability condition in $\Sigma$ does.
\end{lem}

\subsection{Bridgeland moduli spaces and their Bayer--Macr\`i divisors}\label{subsection: Bridgeland moduli spaces and bayer macri divisor}

Unless otherwise stated, by a point of a scheme or an algebraic space
we mean a closed point.

\begin{dfn}[{\cite{alper_2013_good_moduli_spaces_for_artin_stacks}}]\label[dfn]{definition: moduli spaces}
Let $\pi\colon\MC\to M$ be a morphism from an algebraic stack to an algebraic space over $\CB$.
It is called a \emph{good moduli space} if $\pi$ is quasi-compact, the natural map $\OO_M\to\pi_*\OO_\MC$ is an isomorphism, and $\pi_*\colon\Qcoh(\MC)\to\Qcoh(M)$ is exact.
\end{dfn}
\begin{prop}[{\cite[Proposition~4.7, Lemma~4.15, Theorem~6.6]{alper_2013_good_moduli_spaces_for_artin_stacks}}]
\label[prop]{proposition: good moduli spaces}
Let $\pi\colon\MC\to M$ be a good moduli space with $\MC$ locally noetherian.
Then the following hold.
\begin{enumerate}
\item $\pi$ is universal for morphisms to algebraic spaces.
\item Good moduli spaces are preserved under base change and products.
\end{enumerate}
\end{prop}
For $\sigma=(Z,\PC)\in\Stab(X)$ and $v\in\Knum(X)$, let $\MC_\sigma(v)$ be the moduli stack of $\sigma$-semistable objects of class $v$ and phase in $(0,2]$, and $M_\sigma(v)$ its good moduli space.

\begin{dfn}[{\cite[Proposition and Definition~3.2]{bayer_macri_2014_projectivity_and_birational_geometry_of_bridgeland_moduli_spaces}}]\label[dfn]{definition: BM class}
The \emph{Bayer--Macr\`i divisor} of a family $\EC\in\MC_\sigma(v)(T)$ is the real numerical Cartier divisor class
$\ell_{\sigma,\EC}\in N^1(T)_\RB$ determined by
\begin{equation}\label{equation: Bayer Macri class}
\deg_C\ell_{\sigma,\EC}=-\Im\frac{Z(\rderived \pi_{X*}\EC_C)}{Z(v)}
\end{equation}
for every morphism from a smooth projective curve $C$ to $T$.
Here $\EC_C$ is the derived pullback of $\EC$ to $X\times C$ and $\pi_X\colon X\times C\to X$ is the projection.
\end{dfn}

We use the following existence and positivity theorem.

\begin{thm}[{\cite[Section~21]{bayer_lahoz_macri_perry_stellari_2021_stability_conditions_in_families}}, {\cite[Remark~8.18]{preprint_chunyi_zhiyu_ziqi_emanuele_alexander_paolo_xiaolei_2026_stability_conditions_and_moduli_spaces_on_projective_families}}]\label{theorem: good moduli and positivity}
Under \cref{setup: basic conditions of sigma}, let $v\in\Knum(X)$ with $Z(v)\ne0$. 
Then the following hold.
\begin{enumerate}
\item The stack $\MC_\sigma(v)$ is an open substack of finite type in the stack of relatively perfect
complexes with vanishing negative self-extensions on each geometric fiber.
\item The stack $\MC_\sigma(v)$ has a proper good moduli space $M_\sigma(v)$.
The closed points of $M_\sigma(v)$ parametrize the $S$-equivalence classes of objects in $\MC_\sigma(v)(\CB)$.
\item There is a strictly nef class $\ell_\sigma^v$ on $M_\sigma(v)$ such that
$h^*\ell_\sigma^v=\ell_{\sigma,\EC}$ for every family $\EC\in\MC_\sigma(v)(T)$
with induced morphism $h\colon T\to M_\sigma(v)$.
\end{enumerate}
\end{thm}
We call $\ell_\sigma^v$ the \emph{Bayer--Macr\`i divisor} on $M_\sigma(v)$.
We omit $v$ when it is clear from the context. If $M_\sigma(v)=\emptyset$, we regard $\ell_\sigma^v\coloneqq0$ as ample.
For the rest of this subsection we work under \cref{setup: basic conditions of sigma}.
Note that $\MC_\sigma(v)$ has affine diagonal since $\Ext^i(E,F)=0$ for $E,F\in\PC(\phi)$ and $i<0$
(see \cite[Tag~0DLC and Tag~0DPW]{stacks-project}).
We write $\Mst_\sigma(v)$ for the open subspace of $M_\sigma(v)$ corresponding to the saturated open substack of $\sigma$-stable objects
(see \cite[Remark~6.2]{alper_2013_good_moduli_spaces_for_artin_stacks}).

\begin{rem}\label[rem]{remark: change of central charge}
Suppose that $Z(v)\ne0$ and let $\phi_\sigma(v)\in(0,2]$ be the phase of $v$.
The shift $[2m]$ identifies the families of phase $\phi_\sigma(v)$ with those of phase
$\phi_\sigma(v)+2m$. If $1<\phi_\sigma(v)\leq2$, the shift $[-1]$ gives
$M_\sigma(v)\simeq M_\sigma(-v)$, with $\phi_\sigma(-v)=\phi_\sigma(v)-1$.
These shifts preserve the Bayer--Macr\`i divisor by \labelcref{equation: Bayer Macri class}.

For $g=(G,\gamma)\in\GLt$, we have
$\PC_{\sigma\cdot g}(\gamma^{-1}(\phi))=\PC_\sigma(\phi)$.
Taking the phase in $(0,2]$ gives an isomorphism
$p\colon M_\sigma(v)\xrightarrow{\sim}M_{\sigma\cdot g}(v)$ by an even shift.
Applying \labelcref{equation: Bayer Macri class} to $Z$ and $G^{-1}Z$ gives
\begin{equation}\label{equation: change of central charge}
p^*\ell_{\sigma\cdot g}
=\frac{\det(G^{-1})\abs{Z(v)}^2}{\abs{G^{-1}Z(v)}^2}\ell_\sigma .
\end{equation}

\end{rem}

\begin{rem}\label[rem]{remark: finiteness from strict nefness}
Let $p\colon Y\to M$ be a proper morphism of algebraic spaces of finite type over $\CB$.
If $p^*D$ is strictly nef for some $D\in N^1(M)_\RB$, then $p$ is finite.
Indeed, by Chow's lemma, a positive-dimensional closed fiber would contain a curve
on which $p^*D$ has degree zero. Thus $p$ is quasi-finite and hence finite.
\end{rem}

The following theorem allows us to lift a morphism $C\to M_\sigma(v)$
to $\MC_\sigma(v)$ after passing to a finite cover of the curve $C$.

\begin{thm}[{\cite[Theorem~1.1]{bejleri_elmanto_satriano_2025_proper_splittings_and_projectivity_for_good_moduli_spaces}}]\label[thm]{lemma: lifting test curves}
Every morphism from a smooth projective curve $C$ to $M_\sigma(v)$ lifts to
$\MC_\sigma(v)$ after a finite surjective morphism $C'\to C$ from a smooth projective curve.
\end{thm}

\subsection{Line bundles on a stack with a good moduli space}\label{subsection: line bundles over a good moduli space}

Let $\pi\colon\MC\to Y$ be a good moduli space, where $\MC$ is an algebraic stack of finite type over $\CB$ with affine diagonal and $Y$ is separated.
For a line bundle $\LC$ on $\MC$, put 
\[R(\LC)\coloneqq\bigoplus\nolimits_{j\geq0}\pi_*\LC^{\otimes j}.
\]

A \emph{point} of $\MC$ means an object $x\in\MC(\CB)$.
We use the same letter for the corresponding morphism $x\colon\Spec\CB\to\MC$, and we put $y\coloneqq\pi\circ x\colon\Spec\CB\to Y$.
For a quasi-coherent sheaf $\FC$ on $\MC$, we write $\FC_x\coloneqq x^*\FC$ for the fiber of $\FC$ at $x$. We also write $\Proj_YR(\LC)$ for the relative Proj of $R(\LC)$ over $Y$ and $\OO(1)$ for its twisting sheaf \cite[Tag~0848]{stacks-project}.

\begin{dfn}\label[dfn]{definition: semistability over a good moduli space}
A point $x$ of $\MC$ is \emph{semistable with respect to $\LC$ over $Y$} if the evaluation map
$y^*(\pi_*\LC^{\otimes j})\to\LC_x^{\otimes j}$
is nonzero for some $j>0$.
We denote the open substack of semistable points by $\MCss(\LC)$.
\end{dfn}

\begin{prop}\label[prop]{proposition: relative Proj of the semistable locus}
The good moduli space of $\MCss(\LC)$ is $\Proj_Y R(\LC)$.
For all sufficiently divisible $k>0$, the algebra $R(\LC^{\otimes k})$ is generated in degree one and
$\LC^{\otimes k}|_{\MCss(\LC)}$ is the pullback of $\OO(1)$ on $\Proj_Y R(\LC^{\otimes k})$.
\end{prop}
\begin{proof}
The open substack $\MCss(\LC)$ is the saturated Proj of $\bigoplus_{j\geq0}\LC^{\otimes j}$ relative to the morphism $\pi$ in the sense of \cite[Definition~3.1]{edidin_rydh_2021_canonical_reduction_of_stabilizers_for_artin_stacks_with_good_moduli_spaces}.
Thus the first assertion follows from \cite[Proposition~3.4]{edidin_rydh_2021_canonical_reduction_of_stabilizers_for_artin_stacks_with_good_moduli_spaces}.

Since $R(\LC)$ is finitely generated by \cite[Lemma~A.2]{alper_hall_rydh_2020_a_luna_etale_slice_theorem_for_algebraic_stacks}, $R(\LC^{\otimes k}) = R(\LC)^{(k)}$ is generated in degree one for all sufficiently divisible $k>0$.
For such $k$, the evaluation map $\pi^*\pi_*\LC^{\otimes k}\to\LC^{\otimes k}$ is surjective on $\MCss(\LC)$ and induces the morphism to $\Proj_Y R(\LC^{\otimes k})$.
Thus, $\LC^{\otimes k}|_{\MCss(\LC)}$ is the pullback of $\OO(1)$.
\end{proof}

\begin{lem}\label[lem]{lemma: semistability on curves}
Let $x$ be a point in $\MC$.
Then $x\in\MCss(\LC)$ if and only if $\deg_{\PP{1}}h^*\LC\geq0$ for every morphism $h\colon\PP{1}\to\MC$ whose restriction to $\AB^1$ is the constant family $x$.
\end{lem}
\begin{proof}
Suppose that $x\in\MCss(\LC)$.
Since $Y$ is separated, $\pi\circ h$ is constant with value $y$.
Pulling back the evaluation map $\pi^*\pi_*\LC^{\otimes j}\to\LC^{\otimes j}$ along $h$, we obtain a morphism
\[
y^*(\pi_*\LC^{\otimes j})\otimes_\CB\OO_{\PP{1}}\to h^*\LC^{\otimes j}.
\]
At each point of $\AB^1$, the fiber of this morphism is identified with the evaluation map $y^*(\pi_*\LC^{\otimes j})\to\LC_x^{\otimes j}$, which is nonzero for some $j>0$.
Thus, $h^*\LC^{\otimes j}$ admits a nonzero section, and hence $\deg_{\PP{1}}h^*\LC\geq0$.

Conversely, suppose that $x\notin\MCss(\LC)$.
By \cite[Lemma~4.14]{alper_2013_good_moduli_spaces_for_artin_stacks}, the total space $\VC\coloneqq\Spec_\MC(\Sym\LC)$ of $\LC^{-1}$ has good moduli space $q\colon\VC\to\Spec_Y R(\LC)$.
For $v\in\LC_x^{-1}$, the point $q(x,v)$ is determined by the composites $y^*(\pi_*\LC^{\otimes j})\to\LC_x^{\otimes j}\xrightarrow{v^{\otimes j}}\CB$ for $j\geq0$.
By \cref{definition: semistability over a good moduli space}, the evaluation map $y^*(\pi_*\LC^{\otimes j})\to\LC_x^{\otimes j}$ is zero for every $j>0$, so $q(x,v)$ does not depend on $v$.
Fix $v\ne0$.
The unique closed point $z$ of $q^{-1}(q(x,v))$ lies in the closure of $(x,v)$ and on the zero section, and has a linearly reductive stabilizer \cite[Propositions~9.1 and~12.14]{alper_2013_good_moduli_spaces_for_artin_stacks}.

By \cite[Section~1.3]{alper_hall_rydh_2020_a_luna_etale_slice_theorem_for_algebraic_stacks}, there is a map $f\colon[\AB^1/\GB_m]\to\VC$ with $f(1)\simeq(x,v)$ and $f(0)\simeq z$.
Composing with the map $\PP{1}\to[\AB^1/\GB_m]$ defined by $\OO_{\PP{1}}(1)$ and a nonzero section vanishing at $\infty$ gives a map $\PP{1}\to\VC$ constant with value $(x,v)$ on $\AB^1$ and taking $\infty$ to $z$.
The pullback of $\LC^{-1}$ to $\VC$ has a tautological section.
The pullback of this section to $\PP{1}$ is a nonzero section of $h^*\LC^{-1}$ vanishing at $\infty$, where $h\colon\PP{1}\to\MC$ is the induced map.
Hence $\deg_{\PP{1}}h^*\LC<0$.
\end{proof}

\begin{lem}\label[lem]{lemma: opposite line bundles}
Let $\LC_\pm$ be line bundles on $\MC$, $M_\pm\coloneqq\Proj_Y R(\LC_\pm)$ and $L_0$ a line bundle on $Y$ such that $\LC_+\otimes\LC_-\simeq\pi^*L_0^{\otimes2}$.
Assume that $Y$ is proper and $R(\LC_\pm)$ are generated in degree one.
Let $W\subset Y$ be a closed subspace such that $\LC_\pm$ descend over $U \coloneqq Y\setminus W$.
If $\OO_{M_+}(1)$ is ample and $\OO_{M_-}(1)$ is nef, then $L_0$ is ample if and only if $L_0|_W$ is ample.
\end{lem}
\begin{proof}
The ``only if'' part is clear.
Conversely, assume that $L_0|_W$ is ample.
By \cite[Theorem~1.6]{fujino_miyamoto_2023_nakaimoishezon_ampleness_criterion_for_real_line_bundles},
it suffices to show that $L_0^d\cdot V>0$ for every integral closed subspace $V\subset Y$ of dimension $d>0$ with $V\not\subset W$.

Let $p_\pm\colon M_\pm\to Y$ be the projections and $B_\pm$  be the line bundles on $U$ such that $\LC_\pm|_{\pi^{-1}(U)}\simeq\pi^*B_\pm$.
Since $\pi_*\OO_\MC\simeq\OO_Y$, we have
\[
p_\pm^{-1}(U)\simeq \Proj_U (R(\LC_\pm)|_U)\simeq\Proj_U\bigoplus_{j\geq0}B_\pm^{\otimes j}\simeq U.
\]
Let $\widetilde V$ be the reduced closure of $V\cap U$ in $M_+\times_Y M_-$ and $h_\pm\colon\widetilde V\to M_\pm$ be the projections.
Put $h\coloneqq p_+\circ h_+=p_-\circ h_-$, $A_\pm\coloneqq h_\pm^*\OO_{M_\pm}(1)$, $A\coloneqq A_+\otimes A_-$ and $H\coloneqq h^*L_0^{\otimes2}$.

We claim that $H\simeq A\otimes\OO_{\widetilde{V}}(D)$ for some effective Cartier divisor $D$ supported on $h^{-1}(W)$.
Consider the natural morphisms
\[
q\colon h^*(\pi_*\LC_+\otimes\pi_*\LC_-)\to A,\quad
\mu\colon\pi_*\LC_+\otimes\pi_*\LC_-\to\pi_*(\LC_+\otimes\LC_-)\simeq L_0^{\otimes2}.
\]
Then $q$ is surjective since $R(\LC_\pm)$ are generated in degree one.
Since $(\pi_*\LC_\pm)|_U\simeq B_\pm$, both $q$ and $h^*\mu$ are isomorphisms over $V\cap U$.
In particular, the image of $\ker q$ under $h^*\mu$ is a torsion subsheaf of $H$ and hence zero.
Thus, there exists a unique morphism $s\colon A\to H$ such that $h^*\mu=s\circ q$, and $s$ is an isomorphism over $V\cap U$.
Regarding $s$ as a section of $H\otimes A^{-1}$, we obtain the claim by putting $D\coloneqq\operatorname{div}(s)$.

Since $h(D)\subset W$, $H|_D$ is nef by the ampleness of $L_0|_W$.
Moreover, the self-intersection number $A_+^d$ is positive since $h_+$ is birational onto its image and $\OO_{M_+}(1)$ is ample.
Thus, by the projection formula and the nefness of $A_\pm$, we obtain
\begin{equation*}
2^d(L_0^d\cdot V)=H^d
=A^d+\sum_{i=0}^{d-1}H^iA^{d-1-i}\cdot D
\geq A^d\geq A_+^d>0.\qedhere
\end{equation*}
\end{proof}

\section{Variation of the Bayer--Macr\`i divisor}\label{section: wall crossing}

Let $X$ be a projective scheme over $\CB$. 
In this section, we prove \cref{theorem in intro: propagation}. 

\begin{lem}\label[lem]{lemma: local semistability}
Let $\Sigma\subset\Stab(X)$ be a connected component satisfying \cref{setup: basic conditions of sigma}.
Let $\sigma\in\Sigma$ and $v\in\Knum(X)$ with $Z_\sigma(v)=\sqrt{-1}$, and put $\BC\coloneqq\PC_\sigma(1/2)$.
For every $\tau$ in a sufficiently small neighborhood $\VC$ of $\sigma$ in the set $\{\eta\in\Sigma\mid Z_\eta(v)=\sqrt{-1}\}$,
we have $\BC\subset\AC_\tau$ and the following hold.
\begin{enumerate}
\item\label{item: inclusion of semistable stacks}
$\MC_\tau(v)$ is an open substack of $\MC_\sigma(v)$.
\item\label{item: stability in the slice}
An object $E\in\BC$ of class $v$ is $\tau$-semistable if and only if
$\Re Z_\tau(F)\geq0$ for every subobject $F\subset E$ in $\BC$.
\end{enumerate}
\end{lem}
\begin{proof}
We can prove as in the proof of \cite[Lemma~3.1]{preprint_genki_tomoki_2026_disconnectedness_of_stability_manifolds_and_their_geometric_loci_and_separation_of_braid_orbits_of_semiorthogonal_decompositions}.
Let $\tau\in\Sigma$ with $Z_\tau(v)=\sqrt{-1}$ and $r\coloneqq d(\sigma,\tau)<1/4$.
Let $E$ be an object of class $v$ in $\BC$ or $\PC_\tau(1/2)$.
Take a $\tau$-Harder--Narasimhan factor $F$ of $E$.
We show that $F\in\BC$. Let $G$ be a $\sigma$-Harder--Narasimhan factor of $F$.
Since $Z_\sigma(v)=Z_\tau(v)=\sqrt{-1}$, we have $\abs{\phi_\tau(F)-1/2}\leq r$ and $m_\tau(F)\leq m_\tau(E)\leq e^r$ by \cref{definition: mass and metric}.
Therefore, we obtain $\abs{\phi_\sigma(G)-1/2}\leq2r$ and
\[
\norm{[G]}\leq c_\sigma\abs{Z_\sigma(G)}\leq c_\sigma m_\sigma(F)\leq c_\sigma e^r m_\tau(F)\leq c_\sigma e^{2r}<2c_\sigma.
\]
Since $\Knum(X)$ is a lattice and $0<\phi_\sigma(G)<1$, only finitely many classes $[G]$ and hence finitely many phases $\phi_\sigma(G)$ occur.
Thus, taking $\VC$ sufficiently small, we have $\phi_\sigma(G)=1/2$ and hence $F\in\BC$.
Note also that $\BC\subset\AC_\tau$ since $\abs{\phi_\tau^\pm(A)-1/2}\leq r<1/4$ for every $0\ne A\in\BC$.

\labelcref{item: inclusion of semistable stacks}: If $E\in\PC_\tau(1/2)$, then $F=E$ and hence $E\in\BC$.
The inclusion $\MC_\tau(v)\subset\MC_\sigma(v)$ is open by \cref{theorem: good moduli and positivity}.

\labelcref{item: stability in the slice}: Since the inclusion $\BC\subset\AC_\tau$ is exact, the ``only if'' part follows from \cite[Proposition~5.3]{bridgeland_2007_stability_conditions_on_triangulated_categories}.
To see the converse, assume that $E$ is $\tau$-unstable.
By the above argument, the $\tau$-Harder--Narasimhan filtration of $E$ is a filtration in $\BC$.
Since $Z_\tau(E)=\sqrt{-1}$, the first factor $F\subset E$ satisfies $1/2<\phi_\tau(F)<1$ and hence $\Re Z_\tau(F)<0$.
\end{proof}

\begin{lem}[cf. {\cite[Lemma~3.3]{bayer_macri_2014_projectivity_and_birational_geometry_of_bridgeland_moduli_spaces}}]
\label[lem]{lemma: positivity on a curve}
Let $\tau=(Z,\PC)\in\Stab(X)$ and $0<\psi\leq1$.
Let $C$ be a smooth projective curve, $c\in C$ a closed point, and $\pi_X\colon X\times C\to X$ the projection.
Suppose that $\EC\in D^b(X\times C)$ satisfies $\EC_t\in\PC(\psi)$ for every $t\in C\setminus\{c\}$ and $\EC_c\in\AC_\tau$.
Then $\rderived\pi_{X*}\EC\in\PC([\psi-1,\psi])$.
In particular, if $\psi=1/2$, then $\Re Z(\rderived\pi_{X*}\EC)\geq0$.
\end{lem}
\begin{proof}
Let $L$ be a very ample line bundle on $C$ and $\pi_C\colon X\times C\to C$ the projection.
Put $F\coloneqq\rderived\pi_{X*}\EC$ and $F_L\coloneqq\rderived\pi_{X*}(\EC\otimes\pi_C^*L)$.
For a nonzero section $s\colon\OO_C\to L$, consider the corresponding exact triangle
\begin{equation}
\label{equation: definitn triangle of F F_L}
F\xrightarrow{u_s}F_L\longrightarrow
\rderived\pi_{X*}(\EC\otimes^{\lderived}\pi_C^*\Coker(s))\longrightarrow F[1].
\end{equation}
The third term belongs to $\langle\EC_t\mid s(t)=0\rangle_{\mathrm{ex}}\subset\AC_\tau$
and to $\PC(\psi)$ if $s(c)\ne0$. 
Take $G_\pm\in\PC(\phi_\pm)$ with $\phi_+>\psi$ and $\phi_-<\psi-1$.
Applying $\Hom(G_+,{-})$ and $\Hom({-},G_-)$ to \labelcref{equation: definitn triangle of F F_L}, we obtain injections
$\Hom(G_+,F)\xrightarrow{u_s\circ-}\Hom(G_+,F_L)$ and
$\Hom(F_L,G_-)\xrightarrow{-\circ u_s}\Hom(F,G_-)$.
For $s(c)\ne0$, both maps are isomorphisms.
Since $u_s$ is linear in $s$, their determinants are homogeneous in $s$ and nonzero for $s\ne0$.
As $h^0(C,L)\geq2$, both have degree zero.
Hence $\Hom(G_+,F)=\Hom(F,G_-)=0$.
Therefore, we obtain $F\in\PC([\psi-1,\psi])$.
The inequality follows from $\Re Z(A)\geq0$ for $A\in\PC([-1/2,1/2])$.
\end{proof}

\begin{setup}\label[setup]{setup: local wall crossing}
Let $\Sigma\subset\Stab(X)$ be a connected component satisfying \cref{setup: basic conditions of sigma}. 
Fix $\sigma\in\Sigma$ and $v\in\Knum(X)$ with $Z_\sigma(v)\ne0$. We may assume that $Z_\sigma(v)=\sqrt{-1}$.
Indeed, take a simply connected open neighborhood $U$ of $\sigma$ in $\Sigma$ such that $Z_\eta(v)\ne0$ for $\eta\in U$.
The map $U\to\GL^+(2,\RB)$ defined by $\eta\mapsto G_\eta$,
where $G_\eta(z)\coloneqq-\sqrt{-1}Z_\eta(v)z$
has a lift $U\to\GLt$, $\eta\mapsto g_\eta$.
Since $\GLt$ is connected, $\eta\cdot g_\eta\in\Sigma$.
Moreover, $Z_{\eta\cdot g_\eta}(v)=G_\eta^{-1}(Z_\eta(v))=\sqrt{-1}$.
By \cref{remark: change of central charge} and \labelcref{equation: change of central charge}, the isomorphism $M_\eta(v)\simeq M_{\eta\cdot g_\eta}(v)$ preserves the stable locus and the Bayer--Macr\`i divisor.

Put $\HC_v\coloneqq\{Z\in\Hom(\Knum(X),\CB)\mid Z(v)=\sqrt{-1}\}$.
Since $\ZC$ is a local homeomorphism, we may take $\VC$ as in \cref{lemma: local semistability} and $\varepsilon>0$ so that $\ZC$ induces a homeomorphism
\[
\ZC|_{\VC}\colon\VC\xrightarrow{\sim}
\{Z\in\HC_v\mid\norm{Z-Z_\sigma}<\varepsilon\}.
\]
Put $\BC\coloneqq\PC_\sigma(1/2)$, $\MC\coloneqq\MC_\sigma(v)$ and $Y\coloneqq M_\sigma(v)$, and write $\pi\colon\MC\to Y$ for the good moduli space. 
For $\tau\in\Sigma$ and $w\in\Knum(X)$, put
$W_\tau(w)\coloneqq(M_\tau(w)\setminus \Mst_\tau(w))_{\mathrm{red}}$.
For $E\in\MC(\CB)$, put
\[
\Delta(E)\coloneqq\{[F]\in\Knum(X)\mid 0\ne F\subsetneq E\text{ in }\BC\},
\quad \Delta\coloneqq\bigcup_{E\in\MC(\CB)}\Delta(E).
\]
Since $0<\abs{Z_\sigma(w)}<1$ for every $w\in\Delta$, the set $\Delta$ is finite by the support property.
For a map $\delta\colon\Delta\to\{-1,0,1\}$, define $\VC_\delta$ be the set of $\tau\in\VC$ satisfying
\[
\Re Z_\tau(w)
\begin{cases}
>0 & \text{if }\delta(w)=1,\\
=0 & \text{if }\delta(w)=0,\\
<0 & \text{if }\delta(w)=-1
\end{cases}
\quad\text{for every }w\in\Delta.
\]
\end{setup}

\begin{rem}\label[rem]{remark: variation in a chamber}
In \cref{setup: local wall crossing}, we have $\sigma\in\VC_0$.
For each nonempty $\VC_\delta$, the following hold.
\begin{enumerate}
\item\label{item: rational stability conditions in a chamber}
$\ZC(\VC_\delta)$ is convex and open in the subspace
\[
\{Z\in\HC_v\mid\Re Z(w)=0\text{ for every }w\in\Delta\text{ with }\delta(w)=0\}.
\]
Since this subspace is defined over $\QB$, rational stability conditions are dense in $\VC_\delta$.
Moreover, $\sigma\in\overline{\VC_\delta}$ since $(1-t)Z_\sigma+tZ_\tau\in\ZC(\VC_\delta)$
for $\tau\in\VC_\delta$ and $0<t\leq1$.
\item\label{item: moduli spaces in a chamber}
Let $\tau\in\VC_\delta$. By \cref{lemma: local semistability}~\labelcref{item: stability in the slice}, an object $E\in\MC(\CB)$ is $\tau$-semistable
if and only if $\delta(w)\geq0$ for every $w\in\Delta(E)$.
Thus, the open substack $\MC_\tau(v)\subset\MC$ is independent of $\tau\in\VC_\delta$, and so is its good moduli space $M_\tau(v)$.
\item\label{item: ampleness in a chamber}
Let $\tau_1,\tau_2\in\VC_\delta$ and let $W$ be a closed subspace of $M_{\tau_1}(v)=M_{\tau_2}(v)$.
Then $\ell_{\tau_1}^v|_W$ is ample if and only if $\ell_{\tau_2}^v|_W$ is ample.
Indeed, by \labelcref{item: rational stability conditions in a chamber}, there exist $\tau_3\in\VC_\delta$ and $0<t<1$ with
$Z_{\tau_2}=(1-t)Z_{\tau_1}+tZ_{\tau_3}$.
Since $-\Im(Z_\tau/Z_\tau(v))=\Re Z_\tau$ for $\tau\in\VC$,
\labelcref{equation: Bayer Macri class} and \cref{lemma: lifting test curves} give
\[
\ell_{\tau_2}^v=(1-t)\ell_{\tau_1}^v+t\ell_{\tau_3}^v.
\]
If $\ell_{\tau_1}^v|_W$ is ample, so is $\ell_{\tau_2}^v|_W$ since $\ell_{\tau_3}^v$ is nef.
The converse follows by symmetry.
\end{enumerate}
\end{rem}

\subsection{Wall crossing for Bridgeland moduli spaces}\label{subsection: wall crossing for Bridgeland moduli spaces}

\begin{dfn}[cf. {\cite[Definition~4.3]{bayer_macri_2014_projectivity_and_birational_geometry_of_bridgeland_moduli_spaces}}, {\cite[proof of Theorem~21.25]{bayer_lahoz_macri_perry_stellari_2021_stability_conditions_in_families}}]\label[dfn]{definition: determinant at a wall}
Let $T$ be a scheme over $\CB$ and write
$\pi_X\colon X\times T\to X$ and $\pi_T\colon X\times T\to T$ for the projections. 
For a $T$-perfect complex $\EC$ on $X\times T$, consider the homomorphism
\[
K_0(\Perf(X))\to\Pic(T),\quad
[\GC]\mapsto\LC_{[\GC]}(\EC)\coloneqq\det\rderived \pi_{T*}(\pi_X^*\GC^\vee\otimes^{\lderived}\EC).
\]
For $\lambda\in K_0(\Perf(X))$, the formation of $\LC_\lambda(\EC)$ commutes with base change in $T$.
We call the induced line bundle $\LC_\lambda$ on $\MC$ the \emph{determinant line bundle} associated with $\lambda$.
Thus, $h^*\LC_\lambda\simeq\LC_\lambda(\EC)$ for every morphism $h\colon T\to\MC$ given by $\EC\in\MC(T)$.
\end{dfn}

We describe $\MC_\tau(v)$ as the semistable locus of a determinant line bundle
(cf. \cite[Proposition~4.4.5(1)]{preprint_daniel_2021_derived_thetastratifications_and_the_dequivalence_conjecture} for K3 surfaces).

\begin{lem}\label[lem]{lemma: determinant semistability at a wall}
In \cref{setup: local wall crossing}, let $\tau\in\VC$ and suppose that $\chi(\lambda,-)=m\Re Z_\tau$ for some $\lambda\in K_0(\Perf(X))$ and $m\in\ZZ_{>0}$.
For $E\in\MC(\CB)$, the following are equivalent.
\begin{enumerate}
\item\label{item: adjacent semistability} $E$ is $\tau$-semistable.
\item\label{item: determinant semistability} $E\in\MCss(\LC_\lambda)(\CB)$.
\end{enumerate}
In particular, $\MC_\tau(v)=\MCss(\LC_\lambda)$ as open substacks of $\MC$.
\end{lem}
\begin{proof}
Let $C$ be a smooth projective curve and $h\colon C\to\MC$ the morphism given by $\EC\in\MC(C)$.
Write $\pi_X\colon X\times C\to X$ and $\pi_C\colon X\times C\to C$ for the projections.
Take $\GC\in\Perf(X)$ with $[\GC]=\lambda$ and put
$B\coloneqq\rderived\pi_{C*}(\pi_X^*\GC^\vee\otimes^{\lderived}\EC)\in\Perf(C)$.
Note that $h^*\LC_\lambda\simeq\det B$ by \cref{definition: determinant at a wall} and, for $t\in C$, $B_t\simeq\RHom_X(\GC,\EC_t)$ by base change.
Since $\rk B=\chi(\GC,\EC_t)=\chi(\lambda,v)=m\Re Z_\tau(v)=0$, 
we obtain the following.
\begin{equation}\label{equation: degree of determinant}
\begin{aligned}
\deg_C h^*\LC_\lambda 
&= \deg_C\det B+(1-g(C))\rk B\\
&=\chi(C,B)=\chi(X\times C,\pi_X^*\GC^\vee\otimes^{\lderived}\EC)\\
&=\chi(X,\GC^\vee\otimes^{\lderived}\rderived\pi_{X*}\EC)\\
&=\chi(\lambda,\rderived\pi_{X*}\EC)
=m\Re Z_\tau(\rderived\pi_{X*}\EC).
\end{aligned}
\end{equation}
For the rest of the proof, take $C=\PP{1}$.

\labelcref{item: adjacent semistability} $\Rightarrow$ \labelcref{item: determinant semistability}: 
Suppose that $E$ is $\tau$-semistable.
By \cref{lemma: semistability on curves}, it suffices to show $\deg_C h^*\LC_\lambda\geq0$
for every $h$ as above satisfying
$\EC|_{X\times(C\setminus\{c\})}\simeq E\boxtimes\OO_{C\setminus\{c\}}$ for some $c\in C$.
Since $E\in\BC\subset\AC_\tau$ is $\tau$-semistable and $Z_\tau(v)=\sqrt{-1}$,
we have $\EC_t\simeq E\in\PC_\tau(1/2)$ for $t\in C\setminus\{c\}$.
Moreover, $\EC_c\in\BC\subset\AC_\tau$ since $\EC\in\MC_\sigma(v)(C)$.
Thus, by \labelcref{equation: degree of determinant} and \cref{lemma: positivity on a curve} with $\psi=1/2$, we obtain
$\deg_C h^*\LC_\lambda=m\Re Z_\tau(\rderived\pi_{X*}\EC)\geq0$.

\labelcref{item: determinant semistability} $\Rightarrow$ \labelcref{item: adjacent semistability}: 
Suppose that $E\in\MCss(\LC_\lambda)(\CB)$.
By \cref{lemma: local semistability}~\labelcref{item: stability in the slice}, it suffices to show $\Re Z_\tau(F)\geq0$ for every subobject $F\subset E$ in $\BC$.
Fix such an $F$ and put $Q\coloneqq E/F$.
We construct a family $\EC\in\MC(C)$ such that
$\EC|_{X\times\AB^1}\simeq E\boxtimes\OO_{\AB^1}$ and $\rderived\pi_{X*}\EC\simeq F$.

Let $\xi\colon Q\to F[1]$ be the extension class of $0\to F\to E\to Q\to0$.
Take a nonzero section $s\colon\OO_C(-1)\to\OO_C$ vanishing at $\infty\in C$.
Consider the exact triangle
\begin{equation}
\label{equation: defining triangle of EC}
F\boxtimes\OO_C\longrightarrow\EC\longrightarrow Q\boxtimes\OO_C(-1)
\xrightarrow{\xi\boxtimes s}F[1]\boxtimes\OO_C.
\end{equation}
The triangle splits on $\infty$ since $s(\infty)=0$.
Thus,
$\EC|_{X\times\AB^1}\simeq E\boxtimes\OO_{\AB^1}$ and $\EC_\infty\simeq F\oplus Q$.
Since $F,Q\in\BC$, we have $F\oplus Q\in\BC$ and $[F\oplus Q]=v$.
Moreover, $\EC$ is $C$-perfect since $F\boxtimes\OO_C$ and $Q\boxtimes\OO_C(-1)$ are $C$-perfect.
Hence $\EC\in\MC(C)$.

Let $h\colon C\to\MC$ be the morphism given by $\EC$.
Since $h|_{\AB^1}$ is isomorphic to the constant family $E$, we have $\deg_C h^*\LC_\lambda\geq0$ by \cref{lemma: semistability on curves}.
On the other hand, applying $\rderived\pi_{X*}$ to \labelcref{equation: defining triangle of EC}, we obtain $\rderived\pi_{X*}\EC\simeq F$.
Thus, by \labelcref{equation: degree of determinant},
\[
\Re Z_\tau(F)=\frac{1}{m}\deg_C h^*\LC_\lambda\geq0.\qedhere
\]
\end{proof}

\begin{prop}\label[prop]{lemma: relative wall crossing}
In \cref{setup: local wall crossing}, let $\tau_0\in\VC_0$ and $\tau_\pm\in\VC$ be rational stability conditions such that
$Z_{\tau_+}+Z_{\tau_-}=2Z_{\tau_0}$.
Put $M_\pm\coloneqq M_{\tau_\pm}(v)$, $\ell_\pm\coloneqq\ell_{\tau_\pm}^v$ and $\ell_0\coloneqq\ell_{\tau_0}^v\in N^1(Y)_\RB$.
Let $p_\pm\colon M_\pm\to Y$ be the morphisms induced by the inclusions $\MC_{\tau_\pm}(v)\subset\MC_{\tau_0}(v)=\MC$.
Then there are $m\in\ZZ_{>0}$, line bundles $\LC_\pm$ on $\MC$ and $L_0$ on $Y$ satisfying the following.
\begin{enumerate}
\item $M_\pm\simeq\Proj_Y R(\LC_\pm)$ over $Y$ with $R(\LC_\pm)$ generated in degree one.
\item $\LC_+$ and $\LC_-$ descend over $\Mst_\sigma(v)$.
\item We have 
\begin{equation}\label{equation: opposite determinants} 
c_1(\OO_{M_\pm}(1))=m\ell_\pm,\quad c_1(L_0)=m\ell_0,\text{ and }
\LC_+\otimes\LC_-\simeq\pi^*L_0^{\otimes2}.
\end{equation}
\end{enumerate}
\end{prop}
\begin{proof}
The Euler pairing gives a surjection $K_0(\Perf(X))_\QB\to\Hom(\Knum(X),\QB)$ by the definition of $\Knum(X)$.
Since $\tau_0$ and $\tau_+$ are rational, after clearing denominators we may take $\lambda_0,\lambda_+\in K_0(\Perf(X))$ and $m\in\ZZ_{>0}$ such that
$\chi(\lambda_0,-)=m\Re Z_{\tau_0}$ and $\chi(\lambda_+,-)=m\Re Z_{\tau_+}$.
Put $\lambda_-\coloneqq2\lambda_0-\lambda_+$ and $\LC_\pm\coloneqq\LC_{\lambda_\pm}$.
Then $\chi(\lambda_-,-)=m\Re Z_{\tau_-}$.
By \cref{remark: variation in a chamber}~\labelcref{item: moduli spaces in a chamber} and \cref{lemma: determinant semistability at a wall}, we have
$\MCss(\LC_{\lambda_0})=\MC_{\tau_0}(v)=\MC$ and $\MCss(\LC_\pm)=\MC_{\tau_\pm}(v)$.
After multiplying $\lambda_0,\lambda_\pm$ and $m$ by a common sufficiently divisible integer, the first assertion follows from \cref{proposition: relative Proj of the semistable locus}.
Moreover, $\LC_{\lambda_0}\simeq\pi^*L_0$ for a line bundle $L_0$ on $Y$ and
$\LC_\pm|_{\MC_{\tau_\pm}(v)}$ are the pullbacks of $\OO_{M_\pm}(1)$.
Thus, the equalities in \labelcref{equation: opposite determinants} follow from
\labelcref{equation: Bayer Macri class,equation: degree of determinant} and \cref{lemma: lifting test curves}.
The isomorphism follows from $\lambda_++\lambda_-=2\lambda_0$ and the additivity of the determinant.

Finally, put $U\coloneqq\Mst_\sigma(v)$.
Since every $\sigma$-stable object of class $v$ is simple in $\BC$,
we have $\pi^{-1}(U)\subset\MC_{\tau_\pm}(v)$ by \cref{lemma: local semistability}~\labelcref{item: stability in the slice}.
Thus, $\LC_\pm$ descend over $U$ since the morphisms $\pi^{-1}(U)\to M_\pm$ factor through $U$ by \cref{proposition: good moduli spaces}.
\end{proof}

\begin{prop}\label[prop]{lemma: ampleness across a wall}
Let $\Sigma$ be as in \cref{setup: local wall crossing}, $\sigma\in\Sigma$ and $v\in\Knum(X)$.
For any $\tau\in\Sigma$ sufficiently close to $\sigma$, the following hold.
\begin{enumerate}
\item\label{item: openness of ampleness} If $\ell_\sigma^v$ is ample, then $\ell_\tau^v$ is ample.
\item\label{item: ampleness at the wall} If $\ell_\tau^v$ and $\ell_\sigma^v|_{W_\sigma(v)}$ are ample, then $\ell_\sigma^v$ is ample.
\end{enumerate}
\end{prop}
\begin{proof}
We may assume that $v\ne0$. For $E\in\MC_\tau(v)(\CB)$, the support property for $\sigma$ and \cref{definition: mass and metric} give
$0<\norm{v}\leq c_\sigma m_\sigma(E)\leq c_\sigma e^{d(\sigma,\tau)}\abs{Z_\tau(v)}$.
Thus, if $Z_\sigma(v)=0$, then $M_\tau(v)=\emptyset$ for $\tau$ sufficiently close to $\sigma$.

Suppose that $Z_\sigma(v)\ne0$.
By the continuity of $\eta\mapsto\eta\cdot g_\eta$ in \cref{setup: local wall crossing}, we may assume that $Z_\sigma(v)=\sqrt{-1}$ and $\tau\in\VC$.

Let $\tau\in\VC_\delta$.
By \cref{remark: variation in a chamber}~\labelcref{item: rational stability conditions in a chamber}, we may take rational $\tau_0\in\VC_0$ and $\tau_+\in\VC_\delta$ such that 
$\norm{Z_{\tau_0}-Z_\sigma}<\varepsilon/3$ and  $\norm{Z_{\tau_+}-Z_\sigma}<\varepsilon/3$.
Since $2Z_{\tau_0}-Z_{\tau_+}\in\HC_v$ and
\[
\norm{2Z_{\tau_0}-Z_{\tau_+}-Z_\sigma}
\leq 2\norm{Z_{\tau_0}-Z_\sigma}+\norm{Z_{\tau_+}-Z_\sigma}<\varepsilon,
\]
there exists a unique $\tau_-\in\VC$ with $Z_{\tau_-}=2Z_{\tau_0}-Z_{\tau_+}$ by \cref{setup: local wall crossing}.
Then $\tau_-$ is rational. We use the notation of \cref{lemma: relative wall crossing}.

\labelcref{item: openness of ampleness}: 
Suppose that $\ell_\sigma^v$ is ample.
Then $\ell_0$ and $L_0$ are ample by \cref{remark: variation in a chamber}~\labelcref{item: ampleness in a chamber} and \labelcref{equation: opposite determinants}.
For $N\in\ZZ_{>0}$, take $\tau_N\in\VC$ with
$Z_{\tau_N}=(1-1/N)Z_{\tau_0}+Z_{\tau_+}/N$.
Since $\Re Z_{\tau_0}(w)=0$ for $w\in\Delta$, we have $\tau_N\in\VC_\delta$.
Thus, $M_{\tau_N}(v)=M_+$ by \cref{remark: variation in a chamber}~\labelcref{item: moduli spaces in a chamber}.
Since $p_+$ is induced by $\MC_{\tau_+}(v)\subset\MC_{\tau_0}(v)$, \labelcref{equation: Bayer Macri class,equation: opposite determinants} and \cref{lemma: lifting test curves} give
\[
mN\ell_{\tau_N}^v=m(N-1)p_+^*\ell_0+m\ell_+
=c_1\bigl(\OO_{M_+}(1)\otimes p_+^*L_0^{\otimes(N-1)}\bigr).
\]
Since $\OO_{M_+}(1)$ is $p_+$-ample and $L_0$ is ample, $\ell_{\tau_N}^v$ is ample for $N\gg0$.
Thus, $\ell_\tau^v$ is ample by \cref{remark: variation in a chamber}~\labelcref{item: ampleness in a chamber}.

\labelcref{item: ampleness at the wall}: 
If $\ell_\tau^v$ and $\ell_\sigma^v|_{W_\sigma(v)}$ are ample, then $\ell_+$ and $\ell_0|_{W_\sigma(v)}$ are ample by \cref{remark: variation in a chamber}~\labelcref{item: ampleness in a chamber}.
Since $\ell_-$ and $\ell_0$ are nef, \labelcref{equation: opposite determinants} and \cref{lemma: opposite line bundles} with $U=\Mst_\sigma(v)$ give ampleness of $L_0$.
Hence $\ell_0$ is ample, and so is $\ell_\sigma^v$ by \cref{remark: variation in a chamber}~\labelcref{item: ampleness in a chamber} again.
\end{proof}

\subsection{Ampleness on a connected component}\label{subsection: ampleness on a connected component}

\begin{lem}\label[lem]{lemma: direct sums}
In \cref{setup: basic conditions of sigma}, let $v_1,\ldots,v_k$ be classes of semistable objects of the same phase and put $v\coloneqq v_1+\cdots+v_k$.
Direct sum induces a finite morphism
\[
\mu\colon
 M_\sigma(v_1) \times \cdots \times M_\sigma(v_k)
\to M_\sigma(v)
\quad
\text{satisfying}
\quad
\mu^*\ell_\sigma^v=\sum_{j=1}^k\frac{Z_\sigma(v_j)}{Z_\sigma(v)}\pr_j^*\ell_\sigma^{v_j}.
\]
\end{lem}
\begin{proof}
The direct sum of families induces the morphism $\mu$ by \cref{proposition: good moduli spaces}.
Let $h\colon C\to\prod\nolimits_j M_\sigma(v_j)$ be a morphism from a smooth projective curve.
By \cref{lemma: lifting test curves}, after a common finite cover of $C$, we may assume that each $\pr_j\circ h$ is induced by $\EC_j\in\MC_\sigma(v_j)(C)$.
Since $Z_\sigma(v_j)/Z_\sigma(v)\in\RB_{>0}$, \labelcref{equation: Bayer Macri class} gives
\[
(\mu\circ h)^*\ell_\sigma^v=\ell_{\sigma,\oplus_j\EC_j}
=\sum_j\frac{Z_\sigma(v_j)}{Z_\sigma(v)}\ell_{\sigma,\EC_j}
=\sum_j\frac{Z_\sigma(v_j)}{Z_\sigma(v)}h^*\pr_j^*\ell_\sigma^{v_j}.
\]
If $h$ is nonconstant, then $\pr_j\circ h$ is nonconstant for some $j$.
Thus, $\mu^*\ell_\sigma^v$ is strictly nef by \cref{theorem: good moduli and positivity}.
Hence $\mu$ is finite by properness and \cref{remark: finiteness from strict nefness}.
\end{proof}

\begin{thm}\label{theorem: propagation}
Let $\Sigma$ be as in \cref{setup: local wall crossing}. Assume that one of the following holds.
\begin{enumerate}
\item\label{item: ampleness for stable locus of dim >=2} There is some $\sigma_0\in\Sigma$ such that $\ell_{\sigma_0}^v$ is ample for every $v\in\Knum(X)$ with $\dim \Mst_{\sigma_0}(v)\geq2$.
\item\label{item: one-dimensional image of Z case} There is an algebraic stability condition $\tau\in\Sigma$.
\end{enumerate}
Then $\ell_\sigma^v$ is ample for every $\sigma\in\Sigma$ and $v\in\Knum(X)$ with $M_\sigma(v)\ne\emptyset$.
\end{thm}
\begin{proof}
First, we see that \labelcref{item: one-dimensional image of Z case} implies \labelcref{item: ampleness for stable locus of dim >=2}.
Since $\tau$ is algebraic, we may take $\varepsilon>0$ such that
$f\coloneqq\Im Z_\tau-\varepsilon\Re Z_\tau$ is positive on every simple object of $\AC_\tau$.
Thus, we have a continuous path $(\tau_t)_{0\leq t\leq1}$ in $\Sigma$ given by
$\AC_{\tau_t}=\AC_\tau$ and $Z_{\tau_t}=(1-t)Z_\tau+t\sqrt{-1}f$.
Since $\PC_{\tau_1}(1/2)=\AC_\tau$, every $\tau_1$-stable object is a shift of a simple object of $\AC_\tau$.
Thus, $\Mst_{\tau_1}(v)$ is finite for every $v\in\Knum(X)$, and \labelcref{item: ampleness for stable locus of dim >=2} holds for $\sigma_0=\tau_1$.

\begin{claim*}\label{Claim: local propagation}
Set $\SC\coloneqq\{\rho\in\Sigma\mid\ell_\rho^v\text{ is ample for every }v\in\Knum(X)\}$.
Let $\sigma\in\Sigma$ be a rational stability condition and $\UC\subset\{\tau\in\Sigma\mid d(\sigma,\tau)<1/4\}$ a connected open subset.
If $\UC$ contains some $\sigma_0$ as in \labelcref{item: ampleness for stable locus of dim >=2}, then $\UC\subset\SC$.
\end{claim*}

We first deduce the theorem from the Claim.
Since $\ZC$ is a local homeomorphism, $\Sigma$ is locally connected and rational stability conditions are dense in $\Sigma$.
Thus, the open subsets $\UC$ as above cover $\Sigma$.
Take $\sigma_0$ as in \labelcref{item: ampleness for stable locus of dim >=2} and $\UC$ in this covering with $\sigma_0\in\UC$.
Then $\sigma_0\in\UC\subset\SC$ by the Claim and hence $\SC\ne\emptyset$.

Let $\rho\in\Sigma$ be in the closure of $\SC$ and take $\UC$ as in the Claim with $\rho\in\UC$.
Since $\UC$ is open, we may take $\rho'\in\UC\cap\SC$.
By the definition of $\SC$, $\ell_{\rho'}^v$ is ample for every $v\in\Knum(X)$.
Thus, taking $\sigma_0=\rho'$ in the Claim gives $\rho\in\UC\subset\SC$.
Hence $\SC$ is open and closed in $\Sigma$, and we obtain $\SC=\Sigma$ by connectedness.
\end{proof}

\begin{proof}[\proofname\ of the Claim]
Fix such a $\sigma_0$ and take $m\in\ZZ_{>0}$ such that $mZ_\sigma(\Knum(X))\subset\ZZ+\sqrt{-1}\ZZ$.
For $v\in\Knum(X)$, we prove that $\ell_\tau^v$ is ample for every $\tau\in\UC$ by induction on
\[
n(v)\coloneqq\abs{mZ_\sigma(v)}^2\in\ZZ_{\geq0}.
\]
Let $\tau\in\UC$ and $0\ne E\in\PC_\tau(\phi)$.
Since $d(\sigma,\tau)<1/4$, the phases of the $\sigma$-Harder--Narasimhan factors of $E$ lie in $(\phi-1/4,\phi+1/4)$.
Thus,
\[
e^{-\sqrt{-1}\pi\phi}Z_\sigma(E)\in\{z\in\CB\mid\Re z>\abs{\Im z}\}.
\]
In particular, if $n(v)=0$, then $M_\tau(v)=\emptyset$ for every $\tau\in\UC$.
Moreover, for $0\ne A_1,A_2\in\PC_\tau(\phi)$, we have $\Re(Z_\sigma(A_1)\overline{Z_\sigma(A_2)})>0$ and hence
\begin{equation}\label{equation: direct summands}
n([A_1\oplus A_2])>n([A_1])+n([A_2]).
\end{equation}

Suppose that $n(v)>0$ and that $\ell_\tau^w$ is ample for every $\tau\in\UC$ and $w\in\Knum(X)$ with $n(w)<n(v)$.
We first show that $\ell_\tau^v|_{W_\tau(v)}$ is ample for every $\tau\in\UC$.
Fix $\tau\in\UC$. We may assume that $W_\tau(v)\ne\emptyset$.
Each point of $W_\tau(v)$ is represented by a direct sum $A_1\oplus A_2$ of two nonzero $\tau$-polystable objects of the same phase.
Put $v_j\coloneqq[A_j]$.
Since $\norm{v_j}\leq c_\tau\abs{Z_\tau(v_j)}<c_\tau\abs{Z_\tau(v)}$, only finitely many pairs $(v_1,v_2)$ occur.
Thus, by \cref{lemma: direct sums}, we have a finite surjective morphism
\[
\mu\colon\coprod_{(v_1,v_2)}\bigl(M_\tau(v_1)\times M_\tau(v_2)\bigr)_{\mathrm{red}}
\longrightarrow W_\tau(v).
\]
For each pair $(v_1,v_2)$, we have $n(v_j)<n(v)$ by \labelcref{equation: direct summands}.
Thus, $\ell_\tau^{v_1}$ and $\ell_\tau^{v_2}$ are ample by the induction hypothesis.
Let $\mu_{v_1,v_2}$ be the restriction of $\mu$ to the corresponding summand.
By \cref{lemma: direct sums}, we have
\[
\mu_{v_1,v_2}^*(\ell_\tau^v|_{W_\tau(v)})
=\frac{Z_\tau(v_1)}{Z_\tau(v)}\pr_1^*\ell_\tau^{v_1}
+\frac{Z_\tau(v_2)}{Z_\tau(v)}\pr_2^*\ell_\tau^{v_2}.
\]
Since both coefficients are positive, $\mu^*(\ell_\tau^v|_{W_\tau(v)})$ is ample.
As $\mu$ is finite and surjective, $\ell_\tau^v|_{W_\tau(v)}$ is ample
by \cref{lemma: ampleness under finite morphisms} below.

We next show that $\ell_{\sigma_0}^v$ is ample.
By \labelcref{item: ampleness for stable locus of dim >=2}, we may assume that $\dim\Mst_{\sigma_0}(v)\leq1$.
Since $\ell_{\sigma_0}^v$ is strictly nef and
$\ell_{\sigma_0}^v|_{W_{\sigma_0}(v)}$ is ample,
the assertion follows from \cref{lemma: ampleness under finite morphisms} applied to the closed immersion
$W_{\sigma_0}(v)\hookrightarrow M_{\sigma_0}(v)$.

Finally, put 
$\UC_v\coloneqq\{\tau\in\UC\mid\ell_\tau^v\text{ is ample}\}$.
Then $\sigma_0\in\UC_v$.
By \cref{lemma: ampleness across a wall}~\labelcref{item: openness of ampleness}, $\UC_v$ is open in $\UC$.
Let $\tau\in\UC$ be in the closure of $\UC_v$ and take $\tau'\in\UC_v$ sufficiently close to $\tau$.
Since $\ell_{\tau'}^v$ and $\ell_\tau^v|_{W_\tau(v)}$ are ample, $\ell_\tau^v$ is ample by \cref{lemma: ampleness across a wall}~\labelcref{item: ampleness at the wall}.
Thus, $\UC_v$ is also closed in $\UC$ and hence $\UC_v=\UC$ by connectedness.
This completes the induction.
\end{proof}

\begin{lem}\label[lem]{lemma: ampleness under finite morphisms}
Let $f\colon Y\to M$ be a finite morphism of proper algebraic spaces
and let $D\in N^1(M)_\RB$ be such that $f^*D$ is ample.
If $f$ is surjective, then $D$ is ample.
The same holds if $D$ is strictly nef and $\dim(M\setminus f(Y))\leq1$.
\end{lem}
\begin{proof}
By \cite[Theorem~1.6]{fujino_miyamoto_2023_nakaimoishezon_ampleness_criterion_for_real_line_bundles},
it suffices to show that $D^d\cdot V>0$ for every integral closed subspace
$V\subset M$ of dimension $d>0$.
If $V\not\subset f(Y)$, then $d=\dim(V\setminus f(Y))=1$ and
$D\cdot V>0$ by strict nefness.
Otherwise, take an irreducible component $V'$ of $(f^{-1}(V))_{\mathrm{red}}$ dominating $V$.
By the projection formula, we have
\[
\deg(V'\to V)(D^d\cdot V)=(f^*D)^d\cdot V'>0.\qedhere
\]
\end{proof}
\section{Projectivity of moduli spaces}
\label{section: projectivity}
Let $X$ be a projective scheme with a closed immersion $\iota\colon X\hookrightarrow\PP{n}$.
The stability conditions $\sigma_{\PP{n}}^{a,b}\in\Stab(\PP{n})$ for $a>0$ and $b\in\RB$ and $\sigma_X^{a,b}\in\Stab(X)$ for $a\gg0$ were constructed in \cite[Sections~5 and~6]{preprint_chunyi_zhiyu_ziqi_emanuele_alexander_paolo_xiaolei_2026_stability_conditions_and_moduli_spaces_on_projective_families}.
Note that these stability conditions vary continuously when $a, b$ vary.
For $Y=\PP{n},X$, write $\sigma_Y^{a,b}=(Z_Y^{a,b},\PC_Y^{a,b})$ and let $\Stab^\dagger(Y)\subset\Stab(Y)$ be the connected component containing $\sigma_Y^{a,b}$.
The component $\Stab^\dagger(X)$ is independent of the embedding
$\iota$ by \cite[Theorem~E]{preprint_yiran_2026_a_remark_on_the_full_support_property}.
We use the following properties.
\begin{itemize}
    \item Both $\sigma_{\PP{n}}^{a,b}$ and $\sigma_X^{a,b}$ satisfy \cref{setup: basic conditions of sigma}
    (\cite[Section~10]{preprint_chunyi_zhiyu_ziqi_emanuele_alexander_paolo_xiaolei_2026_stability_conditions_and_moduli_spaces_on_projective_families}, \cite[Corollary~B]{preprint_yiran_2026_a_remark_on_the_full_support_property}).

    \item For $F\in D^b(X)$, $Z_X^{a,b}(F)=Z_{\PP{n}}^{a,b}(\iota_*F)$.
    
    \item For every $\phi\in\RB$, we have 
    $\iota_*\bigl(\PC_X^{a,b}(\phi)\bigr)\subset\PC_{\PP{n}}^{a,b}(\phi)$ (\cite[Lemma~3.5(2)]{preprint_chunyi_zhiyu_ziqi_emanuele_alexander_paolo_xiaolei_2026_stability_conditions_and_moduli_spaces_on_projective_families}).
\end{itemize}

\label{subsection: proof of the main theorem}
\begin{lem}\label[lem]{lemma: finite morphisms}
Let $f\colon X_1\to X_2$ be a morphism of projective schemes, and let
$\sigma_j=(Z_j,\PC_j)\in\Stab(X_j)$
satisfy \cref{setup: basic conditions of sigma} for $j=1,2$.
Assume that $Z_1=Z_2\circ f_*$ and $\rderived f_*(\PC_1(\phi))\subset\PC_2(\phi)$ for every $\phi\in\RB$.
Then, for every $v\in\Knum(X_1)$, $\rderived f_*$ induces a finite morphism $p\colon M_{\sigma_1}(v)\to M_{\sigma_2}(f_*v)$
such that $p^*\ell_{\sigma_2}=\ell_{\sigma_1}$.
\end{lem}
\begin{proof}
We may assume that $M_{\sigma_1}(v)\ne\emptyset$.
For a scheme $T$ of finite type, put $f_T\coloneqq f\times\id_T$.
By \cite[Lemma~8.11]{preprint_chunyi_zhiyu_ziqi_emanuele_alexander_paolo_xiaolei_2026_stability_conditions_and_moduli_spaces_on_projective_families}, $\rderived(f_T)_*$ preserves $T$-perfect complexes and commutes with restriction to fibers.
Thus, $\rderived(f_T)_*\EC\in\MC_{\sigma_2}(f_*v)(T)$ for $\EC\in\MC_{\sigma_1}(v)(T)$.
By Tor-independent base change, the assignment $\EC\mapsto\rderived(f_T)_*\EC$ defines a morphism of stacks
$\MC_{\sigma_1}(v)\to\MC_{\sigma_2}(f_*v)$, which induces $p$ by \cref{proposition: good moduli spaces}.

To see the statement for the Bayer--Macr\`i divisor, let $h\colon C\to M_{\sigma_1}(v)$ be a morphism from a smooth projective curve.
By \cref{lemma: lifting test curves}, after a finite cover of $C$, we may assume that $h$ is induced by a family $\EC\in\MC_{\sigma_1}(v)(C)$.
Then $p\circ h$ is induced by $\rderived(f_C)_*\EC$.
Since $\pi_{X_2}\circ f_C=f\circ\pi_{X_1}$ for the projections $\pi_{X_j}\colon X_j\times C\to X_j$, \labelcref{equation: Bayer Macri class} gives
\[
\deg_C (p\circ h)^*\ell_{\sigma_2}
=-\Im\frac{Z_2(\rderived f_*\rderived(\pi_{X_1})_*\EC)}{Z_2(f_*v)}
=-\Im\frac{Z_1(\rderived(\pi_{X_1})_*\EC)}{Z_1(v)}
=\deg_C h^*\ell_{\sigma_1}.
\]
Thus, $p^*\ell_{\sigma_2}=\ell_{\sigma_1}$ is strictly nef.
Hence $p$ is finite by properness and \cref{remark: finiteness from strict nefness}.
\end{proof}

\begin{lem}\label[lem]{lemma: projective space}
For $n\geq1$, $a>0$ and $b\in\RB$,
the Bayer--Macr\`i divisor of $\sigma_{\PP{n}}^{a,b}$ is ample on every nonempty moduli space.
\end{lem}
\begin{proof}
Fix $b_0\in\RB$ with $(n-1)/n<b_0<1$ and take $0<a_0\ll1$.
By \cite[Proposition~4.10 and (5.4)]{preprint_chunyi_zhiyu_ziqi_emanuele_alexander_paolo_xiaolei_2026_stability_conditions_and_moduli_spaces_on_projective_families} with $r_0=2$ and $k=n$, there exists $\tau\in\sigma_{\PP{n}}^{a_0,b_0}\cdot\GLt$ such that
$\phi_\tau(\OO_{\PP{n}}[n-1])<0<\phi_\tau(\OO_{\PP{n}}(1))$.
Therefore, \cite[Lemma~3.13(4) and (5.6)]{preprint_chunyi_zhiyu_ziqi_emanuele_alexander_paolo_xiaolei_2026_stability_conditions_and_moduli_spaces_on_projective_families} give $\Omega_{\PP{n}}^i(i+1)[i]\in\AC_\tau$ for $0\leq i\leq n$.
Thus, $\tau$ is algebraic by \cite[Lemma~3.16]{macri_2007_stability_conditions_on_curves} and the assertion follows from \cref{theorem: propagation}.
\end{proof}

\begin{thm}\label{theorem: projectivity on projective schemes}
Let $X$ be a projective scheme over $\CB$ and $\sigma\in\Stab^\dagger(X)$.
For each $v\in\Knum(X)$ with $M_\sigma(v)\ne\emptyset$, the space $M_\sigma(v)$ is a projective scheme and $\ell_\sigma^v$ is ample.
\end{thm}
\begin{proof}
Fix $b\in\RB$ and take $a\gg0$.
Since $\iota_*$ induces a homomorphism $\Knum(X)\to\Knum(\PP{n})$,
it also induces a finite morphism
$p\colon M_{\sigma_X^{a,b}}(v)\to M_{\sigma_{\PP{n}}^{a,b}}(\iota_*v)$
with $p^*\ell_{\sigma_{\PP{n}}^{a,b}}^{\iota_*v}=\ell_{\sigma_X^{a,b}}^v$
by \cref{lemma: finite morphisms}.
Therefore, \cref{lemma: projective space} shows that $\ell_{\sigma_X^{a,b}}^v$ is ample
for every $v\in\Knum(X)$ with $M_{\sigma_X^{a,b}}(v)\ne\emptyset$.
Applying \cref{theorem: propagation} to $\sigma_0=\sigma_X^{a,b}$, we obtain the assertion.
In particular, $M_\sigma(v)$ is projective since it is proper and $\ell_\sigma^v$ is ample.
\end{proof}

\begin{rem}\label[rem]{remark: projectivity in families}
Let $X\to T$ be a flat projective morphism to a quasi-projective variety over $\CB$.
Fix a relatively very ample line bundle on $X$ and let $\sigma=(\sigma_t)$ be a stability condition over $T$ with respect to the Hilbert polynomial.
The moduli stack $\MC$ of $\sigma$-semistable objects of fixed Hilbert polynomial and phase admits a proper good moduli space $M$ over $T$ with Bayer--Macr\`i divisor $\ell\in N^1(M/T)_\RB$ by \cite[Theorems~21.24(3) and~21.25]{bayer_lahoz_macri_perry_stellari_2021_stability_conditions_in_families} and \cite[Remarks~8.18(2) and~10.4]{preprint_chunyi_zhiyu_ziqi_emanuele_alexander_paolo_xiaolei_2026_stability_conditions_and_moduli_spaces_on_projective_families}.
If $\sigma_t\in\Stab^\dagger(X_t)$ for every closed point $t\in T$, then $\ell$ is relatively ample and $M$ is projective over $T$.
For $\sigma$ in the distinguished component of \cite[Theorem~1.1]{preprint_chunyi_zhiyu_ziqi_emanuele_alexander_paolo_xiaolei_2026_stability_conditions_and_moduli_spaces_on_projective_families}, the hypothesis on $\sigma_t$ follows from \cite[Corollary~B]{preprint_yiran_2026_a_remark_on_the_full_support_property}.
Indeed, restriction to $X_t$ is continuous and the image of this component contains $\sigma_{X_t}^{a,b}$ for $a\gg0$ by \cite[Theorem~10.3]{preprint_chunyi_zhiyu_ziqi_emanuele_alexander_paolo_xiaolei_2026_stability_conditions_and_moduli_spaces_on_projective_families}.

To prove the assertion, fix a closed point $t\in T$.
After an even shift, we may assume that the phase lies in $(0,2]$.
Since $\MC_t$ is of finite type and the numerical class in $\Knum(X_t)$ is locally constant \cite[Remark~21.4]{bayer_lahoz_macri_perry_stellari_2021_stability_conditions_in_families}, $\MC_t$ is a finite disjoint union of the stacks $\MC_{\sigma_t}(v)$.
By \cref{proposition: good moduli spaces} and \cite[proof of Theorem~21.25]{bayer_lahoz_macri_perry_stellari_2021_stability_conditions_in_families}, we have
$M_t\simeq\coprod_v M_{\sigma_t}(v)$ and $\ell|_{M_{\sigma_t}(v)}=\ell_{\sigma_t}^v$.
Thus, $M_t$ is a projective scheme and $\ell|_{M_t}$ is ample by \cref{theorem: projectivity on projective schemes}.
Since $\Amp(M_t)$ is open, we can approximate $\ell$ by a rational class whose restriction to $M_t$ is ample.
After clearing denominators, we obtain a line bundle on $M$ which is relatively ample over a neighborhood of $t$ by \cite[Tag~0D3A]{stacks-project}.
Thus, $M$ is a scheme by \cite[Tag~0D32]{stacks-project}, and $\ell$ is relatively ample by \cite[Theorem~1.5]{fujino_miyamoto_2023_nakaimoishezon_ampleness_criterion_for_real_line_bundles}.
\end{rem}